\documentclass[11pt,a4paper]{article}
\usepackage[a4paper,margin=27mm]{geometry}

\usepackage[utf8]{inputenc}
\usepackage[T1]{fontenc}
\usepackage[english]{babel}
\usepackage{fullpage}

\usepackage{amsmath}
\usepackage{amssymb}
\usepackage{amsfonts}
\usepackage{amsthm}
\usepackage{mathtools}
\usepackage{mathrsfs}
\usepackage{bm}
\usepackage{enumitem}

\usepackage{graphicx}
\usepackage{booktabs}
\usepackage{xcolor}

\usepackage[normalem]{ulem}

\usepackage[maxbibnames=99, style=numeric, backend=biber]{biblatex}
\usepackage[
    colorlinks=true,
    linkcolor=blue,
    citecolor=blue,
    urlcolor=blue
]{hyperref}

\newtheorem{theorem}{Theorem}[section]
\newtheorem{proposition}[theorem]{Proposition}
\newtheorem{lemma}[theorem]{Lemma}

\theoremstyle{definition}
\newtheorem{definition}[theorem]{Definition}

\theoremstyle{remark}
\newtheorem{remark}[theorem]{Remark}

\numberwithin{equation}{section}

\newcommand{\R}{\mathbb{R}}

\newcommand{\E}{\mathbb{E}}

\DeclareMathOperator{\Law}{Law}

\title{Submartingale Benamou--Brenier Formula}
\author{Beatrice Acciaio\thanks{Department of Mathematics,
ETH Zürich, Rämistrasse 101, 8092 Zürich, Switzerland.
\newline
\emph{beatrice.acciaio@math.ethz.ch},
\emph{antonio.marini@math.ethz.ch},
\emph{marta.zanardi@math.ethz.ch}},
Antonio Marini\footnotemark[1],
and Marta Zanardi\footnotemark[1]
}

\date{\today \vspace{-20pt}}

\begin{document}

\maketitle

\begin{abstract}

We introduce an analogue of the martingale Benamou--Brenier formula for continuous, strictly positive submartingales with prescribed initial and terminal marginals, taking the Bessel process as reference. Under suitable irreducibility assumptions, we establish that the unique-in-law optimizer is the Euclidean norm of the Bass martingale between rotationally symmetric measures whose radial distributions are the prescribed submartingale marginals. As for the martingale Benamou--Brenier formula, the optimizer is time-consistent.
\\\mbox{ }
\end{abstract}
\section{Introduction}\label{sec:introduction}

Imposing constraints on the dynamics of interpolating processes has opened up new directions in optimal transport, notably through the development of martingale and semimartingale optimal transport \cite{backhoff2020martingale, GuLoWa19}.
In the martingale setting, a canonical interpolation between two prescribed probability measures $\eta,\xi\in\mathcal{P}_2(\R^d)$ is provided by the martingale Benamou--Brenier (MBB) formula, introduced by Backhoff-Veraguas--Beiglböck--Huesmann--Källblad \cite{backhoff2020martingale}
\begin{equation}\tag{MBB}\label{eq:MBB1}
    MBB(\eta,\xi):=\inf_{\substack{M_t=M_0+\int_0^tA_sdB_s\\
    M_0\sim\eta,M_1\sim\xi}}\E\left[\int_0^1\| A_t-I_d\|^2_{HS}dt \right].
\end{equation}
Here, the optimization is performed over the class of square-integrable continuous martingales of the form $M_t=M_0+\int_0^tA_sdB_s$ with initial and terminal distributions $\eta$ and $\xi$, respectively, defined on arbitrary filtered probability spaces satisfying the usual conditions. $B$ is a $d$-dimensional Brownian motion and $A$ is a progressively measurable, matrix-valued process satisfying $\E[\int_0^1\|A_t\|^2_{HS}dt]<\infty$. By Strassen's theorem \cite{Strassen1965}, a martingale with prescribed marginals $\eta$ and $\xi$ exists if and only if $\eta\preceq_c\xi$. We therefore assume that this condition holds.

The cost in (\ref{eq:MBB1}) measures the deviation of the instantaneous volatility $A_t$ of an admissible martingale from that of the reference Brownian motion $B$, so that (\ref{eq:MBB1}) selects a model whose dynamics remain as close as possible to those of the Brownian motion. Moreover, \cite{backhoff2020martingale} establishes that (\ref{eq:MBB1}) admits a unique-in-law optimizer, called \textit{stretched Brownian motion}, which, under appropriate irreducibility and integrability conditions on the prescribed marginals, admits a representation as a \textit{Bass martingale} \cite{backhoff2023bass, Ma26_qxBass} (see Definition~\ref{def:BassMartingale}).

 When the irreducibility condition is not satisfied, the stretched Brownian motion does not admit a global representation as a Bass martingale, but can be decomposed into Bass martingales on the corresponding irreducible components associated with the pair $(\eta, \xi)$ \cite{SchachermayerTschiderer2026}.

In this paper, we introduce an analogous optimization problem for positive submartingales, replacing the Brownian reference with a Bessel process. Our objective is to identify, among positive submartingales with prescribed initial and terminal marginals, the ones whose dynamics are as close as possible to those of a Bessel process.

Recall that, for $d\ge 2$, a $d$-dimensional Bessel process can be obtained as the Euclidean norm $R_t=\|B_t\|$ of a $d$-dimensional Brownian motion $B$  starting away from the origin. Its dynamics are given by
\begin{equation*}
    dR_t=d\beta_t+\frac{d-1}{2R_t}dt,
\end{equation*}
for a suitable one-dimensional Brownian motion $\beta$. 
Motivated by the form of this SDE, we take as the class of admissible processes for our optimization problem the family $\mathcal{S}(\mu,\nu)$ of continuous, strictly positive, square-integrable submartingales with prescribed endpoint distributions $S_0\sim\mu$ and $S_1\sim\nu$, that admit the representation
\begin{equation*}
    dS_t=\sigma_td\beta_t+\frac{\Lambda_t}{2S_t}dt,\qquad\sigma_t,\Lambda_t\ge 0,
\end{equation*}
with $\E[\int_0^1(\sigma_t^2+\Lambda_t)dt]<\infty$. The increasing convex order condition $\mu\preceq_{ic}\nu$ is sufficient to ensure that this class is non-empty for $\mu,\nu\in\mathcal{P}_2((0,\infty))$; see Proposition \ref{prop:correspondence}.

In analogy with \eqref{eq:MBB1}, we define the \textit{submartingale Benamou-Brenier formula} as
\begin{equation}\tag{SBB}\label{eq:SBB}
    SBB(\mu,\nu):=\inf_{S\in\mathcal{S}(\mu,\nu)}\E\left[\int_0^1 \left((\sigma_t-1)^2+\left(\sqrt{\Lambda_t}-\sqrt{d-1} \right)^2 \right)dt \right].
\end{equation}
The first term in the cost measures the deviation of the instantaneous volatility of $S$ from that of the reference Bessel process. The second term penalizes deviations of $\Lambda_t$ from the corresponding reference value $d-1$. As we shall see in Section \ref{sec:The Submartingale Benamou-Brenier formula}, this particular choice of cost arises naturally from the decomposition of the MBB cost into its radial and tangential components for a suitable class of multidimensional martingales. In particular, the cost vanishes precisely when $S$ has the dynamics of a $d$-dimensional Bessel process.

A key feature of this formulation is its connection to the martingale Benamou--Brenier formula between suitable $d$-dimensional distributions. For a probability measure $\mu\in\mathcal{P}_2((0,\infty))$, we define its \textit{canonical radial lift} $\mu^R\in\mathcal{P}_2(\R^d)$ as the radially symmetric distribution on $\R^d$ with radial distribution $\mu$. The connection relies on the fact that any submartingale $S\in\mathcal{S}(\mu,\nu)$ can be realized as the norm of a martingale between $\mu^R$ and $\nu^R$ avoiding the origin, and conversely. 
Although this martingale representation of a given $S\in\mathcal{S}(\mu,\nu)$ is generally not unique, we single out the class of \textit{equi-tangential martingales} (see Definition \ref{def:mequi}). As we shall show, under the irreducibility assumption, the Bass martingale between the canonical radial lifts belongs to this class.

For an equi-tangential martingale, the radial and tangential directions are instantaneously uncorrelated, and the instantaneous variance is the same in all unit tangential directions. The resulting decomposition of the instantaneous variance into radial and tangential components lies at the heart of our approach to \eqref{eq:SBB} and leads to the following main result.

\begin{theorem}[Optimizer of \eqref{eq:SBB}]\label{thm:mainequiv}
    Let $d\ge 2$ and let $\mu,\nu\in\mathcal{P}_2((0,\infty))$ be such that $(\mu^R,\nu^R)$ is irreducible. Then
    \begin{equation}\label{eq:main}
        SBB(\mu,\nu)=MBB(\mu^R,\nu^R).
    \end{equation}
    Moreover, if $M^*$ denotes the Bass martingale from $\mu^R$ to $\nu^R$, then $S^*:=\|M^*\|$ is the unique-in-law optimizer of the SBB problem. 
\end{theorem}

We further establish that the optimal submartingale $S^*$ inherits the time-consistency property of Bass martingales: its restriction to any time subinterval remains optimal for the Submartingale Benamou-Brenier problem between the corresponding intermediate marginals; see Theorem \ref{thm:consistency}.

\paragraph{ Related literature.}
Martingale optimal transport extends classical optimal transport by imposing a martingale constraint on the admissible couplings and has found numerous applications in mathematical finance, ranging from model-independent pricing and robust hedging \cite{BeHePe12,EcGuLiOb21} to model calibration \cite{CoHe21, AcMaPa23, Ma26_volMimicking, BeHaPa26}.
On the theoretical side, dynamic formulations of martingale optimal transport were studied by Huesmann and Trevisan \cite{HuesmannTrevisan2019} and Backhoff-Veraguas et al. \cite{backhoff2020martingale}, the latter introducing the Martingale Benamou-Brenier formula and characterizing its optimizer as stretched Brownian motion. 
The martingale Benamou--Brenier formula has since been applied to financial modeling and calibration \cite{CoHe21,AcMaPa23,Ma26_qxBass,BeHaPa26}, extensively investigated from both theoretical \cite{backhoff2023bass,SchachermayerTschiderer2026,BaScTs23} and numerical perspectives \cite{CoHe21,AcMaPa23,HaJoLoObPa26}, and generalized in several directions, notably through the introduction of $q$-Bass and $q_x$-Bass martingales \cite{tschiderer2024qbass,AcciaioMarini2026FixedPoints,AcMa26_semidiscrete,Ma26_qxBass}.

Particularly relevant to our work is the geometric martingale Benamou--Brenier problem introduced by Backhoff-Veraguas, Loeper, and Obłój \cite{BackhoffLoeperObloj2025}, which extends the classical framework to strictly positive martingales, with geometric Brownian motion as the reference process. Their approach exploits a probabilistic symmetry, based on a suitable change of measure via Girsanov's theorem and a reciprocal transformation, to reduce the geometric optimization problem to the classical martingale Benamou--Brenier formula \eqref{eq:MBB1}, with appropriately transformed marginals. This construction is closely related to change-of-numeraire techniques in martingale transport \cite{CampiLaachirMartini2017,BeiglbockPammerRiess2026}. In a similar spirit, the present paper exploits a geometric symmetry, rather than a probabilistic change of measure, to establish an analogous reduction to the classical martingale Benamou--Brenier formula.

\paragraph{Notations.}
Let $E\subseteq\R^n$ and $F\subseteq\mathbb{R}^m$ be Borel sets with $n,m\ge 1$. We denote by $\mathcal{P}(E)$ the set of probability measures on $E$ and by $\mathcal{P}_2(E)$ the subset of measures with finite second moment. For a random variable $X$, we write $\Law(X)$ for its law. Given a measurable map $T:E\to F$ and a probability measure $\mu\in\mathcal{P}(E)$, $T_\#\mu\in\mathcal{P}(F)$ denotes the pushforward of $\mu$ under $T$. Throughout the paper, all equalities and inequalities between random variables are understood to hold almost surely, unless otherwise stated.

We denote by $\|\cdot\|$ the Euclidean norm on $\R^d$, by $\|\cdot\|_{HS}$ the Hilbert-Schmidt norm on matrices, and by $\mathbb{S}^d_+$ the cone of symmetric positive semidefinite $d\times d$ matrices. Moreover, $I_d$ denotes the identity matrix and $Tr$ the matrix trace. We write $O(d)$ for the orthogonal group, $\mathbb{S}^{d-1}$ for the unit sphere in $\R^d$, and $\sigma_{d-1}$ for the uniform probability measure on $\mathbb{S}^{d-1}$. For $t>0$, we denote by $\gamma_t^d=\mathcal{N}(0,tI_d)$ the centered Gaussian measure with covariance matrix $tI_d$. Finally, for a continuous multidimensional local martingale $M$, we denote by $\langle M\rangle$ its quadratic variation matrix.

\section{Setting and Preliminary Results}\label{sec:Setting and Preliminary Results}
In this section, we introduce the admissible classes of processes considered throughout the paper and establish the correspondence between them. Unless otherwise specified, we fix an integer $d\ge 2$ and work on the time interval $[0,1]$. All processes are defined on suitable filtered probability spaces satisfying the usual conditions, which may be enlarged whenever necessary.

We begin by introducing a natural way to associate probability measures on the positive half-line with radially symmetric measures on $\R^d$.

\begin{definition}[Canonical radial lift]\label{def:canlift}
    Let $\rho\in\mathcal{P}((0,\infty))$. We define its \textit{canonical radial lift} $\rho^R\in\mathcal{P}(\R^d)$ by $\rho^R:=\Law(RU)$, where $R\sim\rho$, $U\sim\sigma_{d-1}$, and $R$ and $U$ are independent.
\end{definition}

By construction, $\rho^R$ is radially symmetric, meaning that $Q_\#\rho^R=\rho^R$ for any $Q\in O(d)$. Letting $p(x):=\|x\|$, we call $p_\#\eta$ the \textit{radial distribution} of a probability measure $\eta$ on $\mathbb R^d$. In particular, $p_\#\rho^R=\rho$. Conversely, every radially symmetric probability measure on $\mathbb R^d$ is uniquely determined by its radial distribution.

We next introduce multidimensional martingales with prescribed endpoint distributions, which serve as the counterparts of the submartingales studied in this paper.

\begin{definition}[Admissible martingales]\label{def:calm}
    Let $\eta,\xi\in\mathcal{P}_2(\R^d)$. We denote by $\mathcal{M}(\eta,\xi)$ the class of continuous, square-integrable $\R^d$-valued martingales $M=(M_t)_{t\in[0,1]}$ with absolutely continuous quadratic variation and endpoint distributions $M_0\sim\eta$ and $M_1\sim\xi$.
\end{definition}

Every martingale $M\in\mathcal{M}(\eta,\xi)$ admits, possibly on an enlarged probability space, a Brownian representation $dM_t=A_tdB_t$, where $A$ is a progressively measurable matrix-valued process satisfying $\E[\int_0^1\|A_t\|_{HS}^2dt]<\infty$. The matrix $a_t:=A_tA_t^\top\in\mathbb{S}^d_+$ is the instantaneous covariance matrix of $M$.

\begin{remark}[Optimality of the symmetric volatility matrix]\label{rem:symmetricvolatility}
The Brownian representation of a martingale is not unique, since different volatility matrices may generate the same instantaneous covariance matrix. Among all volatility matrices with a given covariance matrix $a\in\mathbb{S}^d_+$, its symmetric positive semidefinite square root $a^{1/2}$ minimizes the Hilbert-Schmidt distance to the identity. Since every $M\in\mathcal{M}(\eta,\xi)$ admits a Brownian representation with this choice of volatility, possibly on an enlarged probability space, we may equivalently write
\begin{equation*}
    MBB(\eta,\xi)=\inf_{\substack{M\in\mathcal{M}(\eta,\xi)\\ \Sigma_t=(d\langle M\rangle_t/dt)^{1/2}}}\E\left[\int_0^1\|\Sigma_t-I_d\|^2_{HS}dt\right].
\end{equation*}
In particular, this formulation of the cost is independent of the choice of Brownian representation.
\end{remark}

Among the martingales in $\mathcal{M}(\eta,\xi)$, we now distinguish those whose instantaneous covariance matrix has a specific structure relative to the radial direction. To this end, we say that a continuous process $M=(M_t)_{t\in[0,1]}$ avoids the origin if $\mathbb{P}(M_t\ne 0\, \forall t\in[0,1])=1$. For any $M\in\mathcal{M}(\eta,\xi)$ avoiding the origin, let
\begin{equation*}
    e_t:=\frac{M_t}{\|M_t\|},\qquad P_t:=e_te_t^\top,\qquad Q_t:=I_d-P_t,
\end{equation*}
where $P_t$ and $Q_t$ are the orthogonal projections onto the radial direction and its orthogonal complement, respectively. We define the instantaneous radial variance and total tangential variance by
\begin{equation*}
    \sigma_t^2:=e_t^\top a_te_t,\qquad \Lambda_t:=Tr(Q_ta_t),
\end{equation*}
so that $Tr(a_t)=\sigma_t^2+\Lambda_t$.

\begin{definition}[Equi-tangential martingales]\label{def:mequi}
    The class $\mathcal{M}_{equi}(\eta,\xi)$ consists of all martingales $M\in\mathcal{M}(\eta,\xi)$ avoiding the origin and whose instantaneous covariance matrix satisfies
    \begin{equation}
    a_t=\sigma_t^2P_t+v_t^2Q_t,\qquad \text{with}\quad v_t^2:=\frac{\Lambda_t}{d-1}, \qquad\qquad dt\otimes d\mathbb{P}\text{-a.e.}
\end{equation}
\end{definition}

Thus, for an equi-tangential martingale, the total tangential variance $\Lambda_t$ is distributed equally among the $d-1$ orthogonal tangential directions.

We now introduce the class of admissible submartingales, which we will show can be represented as the Euclidean norms of martingales in $\mathcal{M}_{equi}(\mu^R,\nu^R)$.

\begin{definition}[Admissible submartingales]\label{def:cals}
For $\mu,\nu\in\mathcal{P}_2((0,\infty))$, let $\mathcal{S}(\mu,\nu)$ be the class of continuous, square-integrable submartingales $S=(S_t)_{t\in[0,1]}$ satisfying $S_0\sim\mu$, $S_1\sim\nu$ and $\mathbb{P}(S_t>0\, \forall t\in[0,1])=1$, and whose dynamics admit the representation
    \begin{equation}\label{eq:sdyn}
        dS_t=\sigma_td\beta_t+\frac{\Lambda_t}{2S_t}dt,\qquad\sigma_t,\Lambda_t\ge 0,
    \end{equation}
where $\beta$ is a one-dimensional Brownian motion and $\sigma,\Lambda$ are progressively measurable processes satisfying $\E[\int_0^1(\sigma_t^2+\Lambda_t)dt]<\infty$.
\end{definition}
The elements of $\mathcal{S}(\mu,\nu)$ are understood as processes together with their underlying filtrations. For a fixed filtration, the coefficients $\sigma$ and $\Lambda$ in \eqref{eq:sdyn} are uniquely determined up to $dt\otimes d\mathbb{P}$-null sets.

To investigate the non-emptiness of the admissible classes, we start by recalling the notions of convex and increasing convex order. For a convex set $E\subseteq\R^d$, and distributions $\mu,\nu\in\mathcal{P}_2(E)$, $\mu$ is dominated by $\nu$ in \textit{convex order}, denoted by $\mu\preceq_c\nu$, if
\begin{equation*}
\int_E\varphi(x)\mu(dx)\le\int_E\varphi(x)\nu(dx)
\end{equation*}
for every convex function $\varphi:E\to\R$ for which the integrals are well-defined. 
If the same inequality holds for every increasing convex function $\varphi:E\to\R$, we say that $\mu$ is dominated by $\nu$ in \textit{increasing convex order}, denoted by $\mu\preceq_{ic}\nu$.

These notions play a central role in Strassen's theorem, which characterizes convex order (resp., increasing convex order) in terms of the existence of a martingale (resp., submartingale) with prescribed marginals \cite{Strassen1965}. The following proposition establishes the connection between these two orders through the canonical radial lift.

\begin{proposition}\label{prop:equivorder}
    Let $\mu,\nu\in\mathcal{P}_2((0,\infty))$. Then $\mu\preceq_{ic}\nu$ if and only if $\mu^R\preceq_c\nu^R$.
\end{proposition}
\begin{proof}
    Suppose first that $\mu\preceq_{ic}\nu$. For a convex function $\varphi:\R^d\to\R$, define the function $g:[0, \infty) \to \R$
    \begin{equation*}
        g(r):=\int_{\mathbb{S}^{d-1}}\varphi(r\theta)\sigma_{d-1}(d\theta),\qquad r\in [0,\infty).
    \end{equation*}
    The function $g$ is convex and increasing. Therefore, $\mu^R\preceq_c\nu^R$ since
    \begin{align*}
        \int_{\R^d}\varphi(x)\mu^R(dx)&=\int_0^\infty g(r)\mu(dr)\le\int_0^\infty g(r)\nu(dr)=\int_{\R^d}\varphi(x)\nu^R(dx).
    \end{align*}

    Conversely, suppose that $\mu^R\preceq_c\nu^R$ and let $f:(0,\infty)\to\R$ be increasing and convex. Note that the limit $f(0):=\lim_{r\downarrow0}f(r)$ exists and is finite, so that defining $f$ at zero by its limit gives an increasing convex extension to $[0,\infty)$. Consequently, the function $\varphi:\R^d\to\R$ defined by $\varphi(x)=f(\|x\|)$ is convex. Hence, $\mu\preceq_{ic}\nu$ since
    \begin{equation*}
        \int_0^\infty f(r)\mu(dr)=\int_{\R^d}f(\|x\|)\mu^R(dx)\le\int_{\R^d}f(\|x\|)\nu^R(dx)=\int_0^\infty f(r)\nu(dr).
    \end{equation*}
\end{proof}

Although Strassen's theorem ensures the existence of a submartingale from $\mu$ to $\nu$ whenever $\mu\preceq_{ic}\nu$, the processes in $\mathcal{S}(\mu,\nu)$ are subject to additional requirements. The following result shows that increasing convex order is sufficient to ensure that $\mathcal{S}(\mu,\nu)$ is non-empty.

\begin{proposition}\label{prop:correspondence}
Let $\mu,\nu\in\mathcal{P}_2((0,\infty))$ satisfy $\mu\preceq_{ic}\nu$. Then the following hold:
    \begin{enumerate}[label=(\roman*)]
        \item \label{it:correspondence-1} Every martingale $M\in\mathcal{M}(\mu^R,\nu^R)$ avoiding the origin induces a submartingale $S\in\mathcal{S}(\mu,\nu)$ through $S_t=\|M_t\|$, $t\in[0,1]$, with coefficients $\sigma_t^2=e_t^\top a_te_t$ and $\Lambda_t=Tr(Q_ta_t)$.
        \item \label{it:correspondence-2} Conversely, every $S\in\mathcal{S}(\mu,\nu)$ admits an equi-tangential martingale lift $M^S\in\mathcal{M}_{equi}(\mu^R,\nu^R)$ such that $\|M^S_t\|=S_t$, $t\in[0,1]$, with instantaneous covariance matrix
        \begin{equation}\label{eq:as}
            a_t^S=\sigma_t^2P_t+\frac{\Lambda_t}{d-1}Q_t.
        \end{equation}
    \end{enumerate}
    In particular, both $\mathcal{S}(\mu,\nu)$ and $\mathcal{M}_{equi}(\mu^R,\nu^R)$ are non-empty.
\end{proposition}
\begin{proof} We start by showing \ref{it:correspondence-1}. For this, let $M\in\mathcal{M}(\mu^R,\nu^R)$ satisfy $\mathbb{P}(M_t\ne 0\, \forall t\in[0,1])=1$. Write $dM_t=A_tdB_t$, $a_t=A_tA_t^\top$, and define $S_t=\|M_t\|$. Since $M$ has continuous paths and almost surely avoids the origin, the stopping times $\tau_n:=\inf\{t\in[0,1]:\|M_t\|\le 1/n\}\wedge 1$ converge almost surely to $1$. Applying Itô's formula to $f(x)=\|x\|$, which is smooth away from the origin, up to $\tau_n$ and then letting $n\to\infty$ yields
\begin{equation*}
dS_t=e_t^\top dM_t+\frac{1}{2S_t}Tr(Q_ta_t)dt=e_t^\top A_tdB_t+\frac{\Lambda_t}{2S_t}dt,
\end{equation*}
where $e_t=M_t/\|M_t\|$, $Q_t=I_d-e_te_t^\top$ and $\Lambda_t=Tr(Q_ta_t)$. Since $d\left\langle \int_0^\cdot e_s^\top A_sdB_s\right\rangle_t=e_t^\top a_te_tdt$, there exists a one-dimensional Brownian motion $\beta$ such that $e_t^\top A_tdB_t=\sigma_td\beta_t$, where $\sigma_t=\sqrt{e_t^\top a_te_t}$. Hence $S$ satisfies \eqref{eq:sdyn}.

Since the Euclidean norm is convex, $S=\|M\|$ is a non-negative submartingale. Moreover, its endpoint distributions follow from the canonical radial lifting property: $S_0=\|M_0\|\sim\mu$ and $S_1=\|M_1\|\sim\nu$. Finally, since $\sigma_t^2+\Lambda_t=Tr(a_t)$, the square-integrability of $M$ implies
        \begin{equation*}
\E\left[\int_0^1(\sigma_t^2+\Lambda_t)dt \right]=\E\left[\int_0^1Tr(a_t)dt \right]=\E[\|M_1\|^2]-\E[\|M_0\|^2]<\infty.
        \end{equation*}
The strict positivity and square-integrability of $S$ follow directly from the corresponding properties of $M$. Therefore $S\in\mathcal{S}(\mu,\nu)$, which shows \ref{it:correspondence-1}.

Let us now turn to the proof of \ref{it:correspondence-2}. Let $S\in\mathcal{S}(\mu,\nu)$. On an extension of the original probability space, let $U_0$ be uniformly distributed on $\mathbb{S}^{d-1}$ and $W$ be a $d$-dimensional Brownian motion, independent of each other and jointly independent of $(S,\sigma,\Lambda,\beta)$. We consider the process $U$ satisfying
\begin{equation*}
dU_t=\frac{\sqrt{\Lambda_t}}{\sqrt{d-1}S_t}Q(U_t)dW_t-\frac{\Lambda_t}{2S_t^2}U_tdt, \qquad Q(u):=\begin{cases}I_d-uu^\top/\|u\|^2 & u\in\R^d\setminus\{0\}, \\ I_d & \text{otherwise.}\end{cases}
\end{equation*}
We claim that $U=(U_t)_{t\in[0,1]}$ takes values on the unit sphere $\mathbb{S}^{d-1}$. Observe that the continuity and strict positivity of $S$ on $[0,1]$, together with the integrability of $\Lambda$, imply $\int_0^1(\Lambda_t/S_t^2)dt\le(\inf_{t\in[0,1]}S_t)^{-2}\int_0^1\Lambda_tdt<\infty$. Together with the local Lipschitz continuity of $Q$ away from the origin, this ensures the existence of a solution up to the stopping time $\tau:=\inf\{t\in[0,1]:\|U_t\|\notin(1/2,2)\}\wedge 1$. Applying Itô's formula to $\|U_t\|^2$ up to $\tau$, we obtain
\begin{equation*}
    d\|U_t\|^2=\frac{\Lambda_t}{S_t^2}(1-\|U_t\|^2)dt.
\end{equation*}
Since $\|U_0\|^2=1$, this implies that $\|U_t\|^2=1$ for every $t\le\tau$. Consequently, $\tau=1$ almost surely, and $U$ is well-defined on $[0,1]$ and remains on $\mathbb{S}^{d-1}$.

Now, define $M^S_t:=S_tU_t$.
Applying Itô's formula, we obtain the following expression, which shows that $M^S$ is a continuous local martingale
\begin{equation*}
    dM^S_t=\sigma_tU_td\beta_t+\sqrt{\frac{\Lambda_t}{d-1}}(I_d-U_tU_t^\top)dW_t.
\end{equation*}
Moreover, since $\E[Tr\langle M^S\rangle_1]=\E\left[\int_0^1(\sigma_t^2+\Lambda_t)dt \right]<\infty$, the square-integrability of $M^S_0=S_0U_0$ shows that $M^S$ is a square-integrable martingale such that $\|M^S_t\|=\|S_tU_t\|=S_t$ for every $t\in[0,1]$. Furthermore, the independence of $\beta$ and $W$ gives \eqref{eq:as}. 

Since $U_0$ is uniformly distributed on $\mathbb{S}^{d-1}$ and independent of $S_0$, we have $M^S_0=S_0U_0\sim\mu^R$. Moreover, conditionally on the original data, $U$ is a spherical Brownian motion with the time change $C_t=\int_0^t\frac{\Lambda_s}{(d-1)S_s^2}ds$. Since the uniform distribution on $\mathbb{S}^{d-1}$ is invariant for spherical Brownian motion, and $U_0$ is independent of the original data, $U_t$ remains uniformly distributed on the sphere, conditionally on the original data, for every $t\in[0,1]$. In particular, $U_1$ is independent of $S_1$, hence $M^S_1=S_1U_1\sim\nu^R$. Therefore, $M^S\in\mathcal{M}_{equi}(\mu^R,\nu^R)$, which shows \ref{it:correspondence-2}.

Finally, \ref{it:correspondence-1} and \ref{it:correspondence-2} imply that $\mathcal{S}(\mu,\nu)\ne\varnothing$ if and only if $\mathcal{M}_{equi}(\mu^R,\nu^R)\ne\varnothing$. In Proposition~\ref{prop:admnonempty}, we show that the former is non-empty, thereby completing the proof.
\end{proof}

\section{Bass Martingales with Radially Symmetric Measures}\label{sec:Martingale Benamou-Brenier with radially symmetric measures}

In this section, we show that the Bass martingale between two radially symmetric distributions $\eta,\xi \in \mathcal{P}_2(\R^d)$ is equi-tangential. This property will play a key role in establishing the optimizers of \eqref{eq:SBB}. We prove this result by exploiting the radial symmetry of the standard Gaussian distribution and showing that the Brenier potential between radially symmetric distributions inherits this symmetry.   

Throughout the remainder of the section, we assume that the pair $(\eta,\xi)$ is irreducible, to ensure the existence of a Bass martingale from $\eta$ to $\xi$.
We recall that a pair $(\eta,\xi)$ is called \textit{irreducible} if $\eta\preceq_c\xi$ and, for every $A,B\subseteq\R^d$ satisfying $\eta(A)>0$ and $\xi(B)>0$, there exists a martingale coupling $\pi$ between $\eta$ and $\xi$ such that $\pi(A\times B)>0$; see \cite{backhoff2023bass}.

We next recall the definition of a Bass martingale and introduce the associated notion of Bass measure.

\begin{definition}[Bass martingale]
\label{def:BassMartingale}
Let $\eta,\xi\in\mathcal{P}_2(\mathbb{R}^d)$. A martingale $M=(M_t)_{t\in[0,1]}$ is called a \emph{Bass martingale} from $\eta$ to $\xi$ if
\[
M_t=\E[\nabla F(B_1)\mid B_t] = T_t(B_t), \qquad t\in[0,1],
\]
for some convex function $F:\mathbb{R}^d\to\mathbb{R}$ and a $d$-dimensional Brownian motion $B$ with a possibly non-trivial initial distribution $\alpha \in \mathcal{P}(\R^d)$, such that $M_0\sim\eta$ and $M_1\sim\xi$. We call such an $\alpha$ \textit{Bass measure} for $M$.
\end{definition}

The Bass measure associated with a given Bass martingale between two prescribed marginals need not satisfy any moment conditions and, additionally, is unique up to translation \cite{AcMaPa23, HaJoLoObPa26}. More precisely, if $\alpha$ is a Bass measure for a given Bass martingale, then $\alpha * \delta_c$ is also a Bass measure for the same Bass martingale for any $c \in \R^d$.

To remove this translational ambiguity without imposing moment assumptions on $\alpha$, define
\begin{equation}\label{eq:canonicalcenter}
    \Phi_\alpha(b):=\int_{\R^d}\left(\sqrt{1+\|x-b\|^2}-\sqrt{1+\|x\|^2} \right)\alpha(dx)
\end{equation}
for $b\in\R^d$. 
This map is finite, continuous, strictly convex and coercive. Therefore, it admits a unique minimizer
\begin{equation*}
    c(\alpha):=\arg\min_{b\in\R^d}\Phi_\alpha(b),
\end{equation*}
 which we call the \textit{canonical center} of $\alpha$.

As established in Lemma~\ref{lemma:canonical}, the canonical center satisfies $c((\tau_b)_\#\alpha)=c(\alpha)+b$ for every $b\in\R^d$, where $\tau_b(x):=x+b$ denotes translation by $b$. Therefore, since $\alpha$ is unique up to translations, there exists a unique measure $\widetilde \alpha$ such that $c(\widetilde \alpha)=0$ and $\widetilde \alpha = \alpha * \delta_{-c(\alpha)}$. We call such a measure a \textit{centered Bass measure}.

The following proposition shows that the centered Bass measure inherits the rotational symmetry of the prescribed marginals.

\begin{proposition}[Rotational symmetry of the centered Bass measure]\label{prop:alpharadsymm}
Let $\eta, \xi \in \mathcal{P}_2(\R^d)$ be radially symmetric and assume that $(\eta, \xi)$ is irreducible. Denote by $(M_t)_{t \in [0,1]}$ the Bass martingale from $\eta$ to $\xi$. If $\alpha \in \mathcal{P}(\R^d)$ is the centered Bass measure for $(M_t)_{t \in [0,1]}$, then $\alpha$ is radially symmetric.
\end{proposition}
\begin{proof}
Let $\alpha$, $B$, $F$, and $T_t(x):=\int_{\R^d}\nabla F(x+z)\gamma^d_{1-t}(dz)$ be the centered Bass measure, the driving Brownian motion, the convex potential, and the associated Bass maps of $M$, respectively, as in Definition~\ref{def:BassMartingale}. Fix $Q\in O(d)$, and set $\alpha_Q:=Q_\#\alpha$, $F_Q(x):=F(Q^\top x)$, $T^Q_t(x):=\int_{\R^d}\nabla F_Q(x+z)\gamma^d_{1-t}(dz)$ and $B^Q_t:=QB_t$. By the radial symmetry of the Gaussian measure, we obtain $T^Q_t(x)=QT_t(Q^\top x)$. Furthermore, $B^Q$ is a $d$-dimensional Brownian motion with initial distribution $\alpha_Q$, and $T_t^Q(B_t^Q)=QM_t$.

Since the endpoint distributions $\eta$ and $\xi$ are radially symmetric, $QM_t$ is also a Bass martingale from $\eta$ to $\xi$. By uniqueness in law of the MBB optimizer, $\Law(QM)=\Law(M)$. 

Thus, $\alpha_Q$ is a Bass measure for $M$. Then, there exists $b_Q\in\R^d$ such that $\alpha_Q=(\tau_{b_Q})_\#\alpha$. Therefore, by Lemma \ref{lemma:canonical}, we obtain $0=Qc(\alpha)=c(\alpha_Q)=c(\alpha)+b_Q=b_Q$, which implies $\alpha_Q=\alpha$. Since $Q\in O(d)$ was arbitrary, the result follows.
\end{proof}

We now recall a well-known property of optimal transport maps: the optimal map between two radially symmetric distributions inherits their radial symmetry.

\begin{proposition}[Radiality of the Brenier map]\label{prop:brenierradial}
    Let $\eta,\xi\in\mathcal{P}(\R^d)$ be radially symmetric. Assume that $\eta$ has strictly positive Lebesgue density, and let $T=\nabla F$ be the gradient of a finite-valued convex function $F:\R^d\to\R$ satisfying $T_\#\eta=\xi$. Then
    \begin{equation*}
        T(x)=h(\|x\|)\frac{x}{\|x\|}\qquad  \text{for Lebesgue a.e. }x\in\R^d\setminus\{0\},
    \end{equation*}
    where $h:(0,\infty)\to[0,\infty)$ is non-decreasing. Moreover, if $\bar\eta:=p_\#\eta$ and $\bar\xi:=p_\#\xi$ denote their radial distributions, where $p(x)=\|x\|$, then $h_\#\bar\eta=\bar\xi$.
\end{proposition}

\begin{proof}
Fix $Q\in O(d)$ and define $F_Q(x):=F(Q^\top x)$. As in the proof of Proposition~\ref{prop:alpharadsymm}, the radial symmetry of $\eta$ and $\xi$ implies that $\nabla F_Q$ also transports $\eta$ to $\xi$. By uniqueness of the Brenier map \cite{McCann1995} and the strict positivity of the density of $\eta$, we have $\nabla F_Q=\nabla F$ Lebesgue-almost everywhere. Hence $F_Q$ and $F$ differ by a constant, which vanishes since $F_Q(0)=F(Q^\top 0)=F(0)$.

Since $Q$ was arbitrary, $F$ is radially symmetric, so $F(x)=\varphi(\|x\|)$ for some convex, non-decreasing function $\varphi:[0,\infty)\to\R$. Consequently, $T$ has the claimed form with $h=\varphi'_+$, which is non-negative and non-decreasing. Finally, $h_\#\bar\eta=\bar\xi$ follows directly from $T_\#\eta=\xi$.
\end{proof}

The following proposition shows that also the intermediate transport maps appearing in Definition \ref{def:BassMartingale} are radially symmetric.

\begin{proposition}[Radiality of the Bass maps]\label{prop:bassradial}
    Let $\eta,\xi\in\mathcal{P}_2(\R^d)$ be radially symmetric and assume that $(\eta,\xi)$ is irreducible. Let $(M_t)_{t\in[0,1]}$ be the Bass martingale from $\eta$ to $\xi$ constructed with the centered Bass measure, and $T_t$ be the maps in Definition~\ref{def:BassMartingale}. Then, for every $t\in[0,1]$, $T_t$ has the form
    \begin{equation}\label{eq:radialbass}
        T_t(x)=h_t(\|x\|)\frac{x}{\|x\|},\qquad x\ne 0,
    \end{equation}
    where $h_t:(0,\infty)\to[0,\infty)$ is non-decreasing. For $t<1$, $T_t$ is smooth and the identity holds pointwise, while for $t=1$ it holds Lebesgue almost everywhere.
\end{proposition}

\begin{proof}
Let $\alpha$ be the centered Bass measure of $M$. By Proposition~\ref{prop:alpharadsymm}, $\alpha$ is radially symmetric. Hence $\rho:=\alpha*\gamma^d_1$ is radially symmetric and has a strictly positive density. Since $(\nabla F)_\#\rho=\xi$, Proposition~\ref{prop:brenierradial} yields the claimed form for $T_1=\nabla F$ Lebesgue-almost everywhere.

For $t \in [0,1)$, the Gaussian convolution $F_t=F*\gamma^d_{1-t}$ is smooth, convex and radially symmetric. Thus $F_t(x)=\varphi_t(\|x\|)$ for some convex, non-decreasing $\varphi_t$, and $T_t=\nabla F_t$ satisfies \eqref{eq:radialbass} pointwise, with $h_t=\varphi_t'$ non-negative and non-decreasing.
\end{proof}

To conclude that Bass martingales are equi-tangential, we need first to establish that the Bass martingale avoids the origin throughout $[0,1]$; see Appendix~\ref{proof:mpositive} for the proof.

\begin{lemma}[Strict positivity of the radial counterpart]\label{lemma:mpositive}
    Let $\eta,\xi\in\mathcal{P}_2(\R^d)$ be radially symmetric such that $(\eta,\xi)$ is irreducible and $\eta(\{0\})=\xi(\{0\})=0$. Let $(M_t)_{t\in[0,1]}$ be the Bass martingale from $\eta$ to $\xi$. Then $\mathbb{P}(M_t\ne 0\, \forall t\in[0,1])=1$. Consequently, the submartingale $S_t:=\|M_t\|$ is strictly positive a.s. throughout $[0,1]$.
\end{lemma}

We are now in a position to state and prove the main result of this section.

\begin{theorem}[Bass martingales between radially symmetric distributions are equi-tangential]\label{thm:bassmequi}
Under the assumptions of Lemma~\ref{lemma:mpositive}, we have $M\in\mathcal{M}_{equi}(\eta,\xi)$.
    More precisely, if $M$ is constructed using the centered Bass measure, set $R_t:=\|B_t\|$. Then its instantaneous covariance matrix satisfies
    \begin{equation*}
        a_t=(h'_t(R_t))^2P_t+\left(\frac{h_t(R_t)}{R_t}\right)^2Q_t,\qquad dt\otimes d\mathbb{P}\text{-a.e.},
    \end{equation*}
    where $P_t$ and $Q_t$ are the radial and tangential projections associated with $M_t$. In particular, its instantaneous radial volatility and total tangential variance are $\sigma_t=h'_t(R_t)$ and $\Lambda_t=(d-1)(h_t(R_t)/R_t)^2$, respectively, and the symmetric positive semidefinite square root $\Sigma_t:=a_t^{1/2}$ is given by
    \begin{equation*}
        \Sigma_t=h'_t(R_t)P_t+\frac{h_t(R_t)}{R_t}Q_t.
    \end{equation*}
\end{theorem}

\begin{proof}
    Without loss of generality, we can assume that $M$ is constructed with the centered Bass measure. By Proposition~\ref{prop:bassradial}, for $t<1$, the Bass map has the radial representation $T_t(x)=h_t(\|x\|)\frac{x}{\|x\|}$ for $x\ne 0$. For $x\ne 0$, define the orthogonal projections $P(x):=xx^\top/\|x\|^2$, and $Q(x):=I_d-P(x)$. Differentiating the radial representation gives
    \begin{equation}\label{eq:DT_t}
        DT_t(x)=h_t'(\|x\|)P(x)+\frac{h_t(\|x\|)}{\|x\|}Q(x).
    \end{equation}
    Since $T_t$ satisfies the backward heat equation, Itô's formula applied to $M_t=T_t(B_t)$ yields $dM_t=DT_t(B_t)dB_t$. Moreover, by Lemma~\ref{lemma:mpositive} and the strict positivity of $h_t$, the radial and tangential projections associated with $M_t$ coincide with those associated with $B_t$. Hence, using \eqref{eq:DT_t}, the instantaneous covariance matrix $a_t=DT_t(B_t)DT_t(B_t)^\top$ has the claimed equi-tangential structure. The expressions for $\sigma_t$ and $\Lambda_t$ follow by taking the radial projection and the tangential trace, respectively. Finally, since $h_t$ is non-negative and non-decreasing, $DT_t(B_t)$ is symmetric positive semidefinite, so that $\Sigma_t=DT_t(B_t)$, yielding the stated expression.
\end{proof}

\section{ The Submartingale Benamou–Brenier Optimizer}\label{sec:The Submartingale Benamou-Brenier formula}

In this section we study the optimizer of the Submartingale Benamou-Brenier formula
\begin{equation}\tag{SBB}\label{eq:SBB}
        SBB(\mu,\nu)=\inf_{S\in\mathcal{S}(\mu,\nu)}C_S(S),\quad C_S(S):=\E\left[\int_0^1\left((\sigma_t-1)^2+\left(\sqrt{\Lambda_t}-\sqrt{d-1} \right)^2 \right)dt \right].
\end{equation}

As we established in Proposition~\ref{prop:correspondence}, admissible submartingales and equi-tangential martingales are related through the Euclidean norm. The following result shows that this correspondence is cost-preserving: the SBB cost of an admissible submartingale coincides with the MBB cost of the corresponding equi-tangential martingale, where the latter, in view of Remark~\ref{rem:symmetricvolatility}, is defined by
\begin{equation*}
    C_M(M):=\E\left[\int_0^1\|\Sigma_t-I_d\|^2_{HS}\,dt\right].
\end{equation*}

\begin{lemma}\label{lemma:costequi}
    Let $M\in\mathcal{M}_{equi}(\mu^R,\nu^R)$, and let $S_t:=\|M_t\|$. Then $C_M(M)=C_S(S)$.
    In particular, for every $S\in\mathcal{S}(\mu,\nu)$, its equi-tangential martingale lift $M^S$, constructed as in Proposition~\ref{prop:correspondence}, satisfies $C_M(M^S)=C_S(S).$
\end{lemma}
\begin{proof}
    Let $M\in\mathcal{M}_{equi}(\mu^R,\nu^R)$. By definition, its instantaneous covariance matrix is of the form $a_t=\sigma_t^2P_t+v_t^2Q_t$, where $P_t$ and $Q_t$ are the orthogonal projections in the radial and tangential direction, respectively. Since $a_t$ is positive semidefinite, its positive semidefinite square root is $\Sigma_t=a_t^{1/2}=\sigma_tP_t+v_tQ_t$. Consequently, $\Sigma_t-I_d=(\sigma_t-1)P_t+(v_t-1)Q_t$, and therefore
    \begin{equation*}
        \|\Sigma_t-I_d\|_{HS}^2=(\sigma_t-1)^2+(d-1)(v_t-1)^2.
    \end{equation*}
    By the equi-tangential covariance structure, $\Lambda_t=(d-1)v_t^2$. Since $v_t\ge 0$, it follows that
    \begin{equation*}
        \|\Sigma_t-I_d\|_{HS}^2=(\sigma_t-1)^2+\left(\sqrt{\Lambda_t}-\sqrt{d-1} \right)^2.
    \end{equation*}
    By Proposition~\ref{prop:correspondence}, the radial process $S_t=\|M_t\|$ belongs to $\mathcal{S}(\mu,\nu)$ and has coefficients $\sigma_t,\Lambda_t$. Integrating and taking expectations yields $C_M(M)=C_S(S)$.

    Finally, by Proposition~\ref{prop:correspondence}, every $S\in\mathcal{S}(\mu,\nu)$ admits an equi-tangential martingale lift $M^S$ satisfying $\|M^S_t\|=S_t$. Applying the identity just established to $M^S$, we obtain $C_M(M^S)=C_S(S)$.
\end{proof}

\begin{theorem}[Equivalence of the SBB and equi-tangential MBB formulas]\label{thm:equivradial}
    For $\mu,\nu\in\mathcal{P}_2((0,\infty))$ such that $\mu\preceq_{ic}\nu$,
    \begin{equation*}
        SBB(\mu,\nu)=\inf_{M\in\mathcal{M}_{equi}(\mu^R,\nu^R)}C_M(M).
    \end{equation*}
In particular, optimizers of the SBB and equi-tangential MBB problems correspond to each other via Proposition~\ref{prop:correspondence}.
\end{theorem}
\begin{proof}
By Proposition~\ref{prop:correspondence} and Lemma~\ref{lemma:costequi}, every $S\in\mathcal{S}(\mu,\nu)$ admits a lift $M^S\in\mathcal{M}_{equi}(\mu^R,\nu^R)$ with $C_M(M^S)=C_S(S)$. Conversely, every $M\in\mathcal{M}_{equi}(\mu^R,\nu^R)$ yields $S=\|M\|\in\mathcal{S}(\mu,\nu)$ with $C_S(S)=C_M(M)$. Thus, the two problems have the same value and their optimizers correspond.
\end{proof}

The previous theorem yields $MBB(\mu^R,\nu^R)\le SBB(\mu,\nu)$, since $\mathcal{M}_{equi}(\mu^R,\nu^R)\subseteq\mathcal{M}(\mu^R,\nu^R)$. Under the irreducibility assumption, Theorem~\ref{thm:bassmequi} ensures that the MBB optimizer belongs to the equi-tangential class, allowing us to establish our main result, Theorem~\ref{thm:mainequiv}.

\begin{proof}[Proof of Theorem~\ref{thm:mainequiv}]
    Let $M^*$ denote the Bass martingale from $\mu^R$ to $\nu^R$. By Theorem~\ref{thm:bassmequi}, $M^*\in\mathcal{M}_{equi}(\mu^R,\nu^R)$, and hence Theorem~\ref{thm:equivradial} yields $SBB(\mu,\nu)=MBB(\mu^R,\nu^R)$. By Proposition~\ref{prop:correspondence} and Lemma~\ref{lemma:costequi}, $S^*:=\|M^*\|$ is an SBB optimizer.

    Conversely, let $\tilde S$ be any SBB optimizer. Its equi-tangential lift $M^{\tilde S}$ satisfies $C_M(M^{\tilde S})=C_S(\tilde S)=MBB(\mu^R,\nu^R)$ and is therefore an MBB optimizer. By uniqueness in law of the MBB optimizer, we obtain $\Law(\tilde S)=\Law(\|M^{\tilde S}\|)=\Law(\|M^*\|)=\Law(S^*)$.
\end{proof}

Furthermore, this result allows us to express the SBB optimizer in terms of the radial functions $h_t$ introduced in Section~\ref{sec:Martingale Benamou-Brenier with radially symmetric measures}.

\begin{proposition}[Representation of the SBB optimizer]
    Under the assumptions of Theorem~\ref{thm:mainequiv}, let $M^*_t=T_t(B_t)$ be the Bass martingale from $\mu^R$ to $\nu^R$ constructed with the centered Bass measure, and set $R_t:=\|B_t\|$. Then the unique-in-law optimizer of \eqref{eq:SBB} is given by $S^*_t=h_t(R_t)$, $t\in[0,1]$. Moreover, its dynamics satisfy
    \begin{equation*}
        dS^*_t=h'_t(R_t)d\beta_t+\frac{d-1}{2}\frac{h_t(R_t)}{R_t^2}dt,
    \end{equation*}
    where $\beta$ is a one-dimensional Brownian motion.
\end{proposition}
\begin{proof}
    By Proposition~\ref{prop:bassradial} and Theorem~\ref{thm:mainequiv}, the optimizer of \eqref{eq:SBB} is given by $S^*_t=\|T_t(B_t)\|=h_t(R_t)$. Moreover, Theorem~\ref{thm:bassmequi} gives $\sigma^*_t=h_t'(R_t)$ and $\Lambda^*_t=(d-1)(h_t(R_t)/R_t)^2$. Substituting these expressions into \eqref{eq:sdyn} yields the claimed SDE.
\end{proof}

\subsection{Time consistency} 
We conclude by establishing the time consistency of the SBB optimizer, building on the corresponding property of the martingale Benamou--Brenier formula \cite{backhoff2020martingale}.

For $0\le s<t\le 1$, let $\mathcal{S}_{[s,t]}(\eta,\xi)$ denote the class in Definition~\ref{def:cals} restricted to $[s,t]$, with endpoint distributions $\eta$ and $\xi$. We define the corresponding SBB and MBB costs by
\begin{align*}
    C_{S}^{[s,t]}(S):=\E\int_s^t\left((\sigma_u-1)^2+\left(\sqrt{\Lambda_u}-\sqrt{d-1}\right)^2\right)du, \qquad
    C_{M}^{[s,t]}(M):=\E\int_s^t\|\Sigma_u-I_d\|^2_{HS}du.
\end{align*}

\begin{theorem}[Time consistency of the SBB optimizer]\label{thm:consistency}
    Under the assumptions of Theorem~\ref{thm:mainequiv}, let $M^*$ be the Bass martingale from $\mu^R$ to $\nu^R$, and set $S^*:=\|M^*\|$. Then, for every $0\le s<t\le 1$,
    \begin{equation*}
        C_{S}^{[s,t]}(S^*)=\inf_{S\in\mathcal{S}_{[s,t]}(\mu^*_s,\mu^*_t)}C_{S}^{[s,t]}(S),
    \end{equation*}
    where $\mu^*_u:=\Law(S^*_u)$.
\end{theorem}

\begin{proof}
By rotational invariance of the martingale Benamou--Brenier formula and uniqueness in law of its optimizer, $\Law(QM^*)=\Law(M^*)$ for every $Q\in O(d)$. Consequently, $\Law(M^*_u)=(\mu^*_u)^R$ for every $u\in[0,1]$.

    By time consistency of the MBB optimizer \cite[Section 2]{backhoff2020martingale}, $M^*$ remains optimal on $[s,t]$ between $(\mu^*_s)^R$ and $(\mu^*_t)^R$. For any $S\in\mathcal{S}_{[s,t]}(\mu^*_s,\mu^*_t)$, let $M^{S}$ be its equi-tangential lift given by Proposition~\ref{prop:correspondence}. Since $M^*$ is equi-tangential by Theorem~\ref{thm:bassmequi}, Lemma~\ref{lemma:costequi} yields $C_{S}^{[s,t]}(S^*)=C_{M}^{[s,t]}(M^*)\le C_{M}^{[s,t]}(M^{S})=C_{S}^{[s,t]}(S)$,
    which concludes the proof.
\end{proof}

\subsection*{Declaration of generative AI and AI-assisted technologies in the manuscript preparation process}

All ideas and results presented in this paper were independently developed and obtained by the authors. ChatGPT (OpenAI) was used solely to assist the authors in improving the exposition of selected parts of the manuscript that they had already written and in checking the correctness of results they had already obtained. The authors have reviewed and edited the manuscript as necessary and take full responsibility for its content.

\appendix
\section{Appendix}

\begin{proposition}
\label{prop:admnonempty}
    Let $\mu,\nu\in\mathcal{P}_2((0,\infty))$ satisfy $\mu\preceq_{ic}\nu$. Then $\mathcal{S}(\mu,\nu)\ne\varnothing$.
\end{proposition}

\begin{proof}
    By Strassen's theorem \cite{Strassen1965}, there exist square-integrable random variables $X,Y$ such that $X\sim\mu$, $Y\sim\nu$ and $U:=\E[Y\mid X]\ge X>0$. Let $G(x,\cdot)$ be the left-continuous quantile function of $\Law(Y|X=x)$, and let $W$ be a standard one-dimensional Brownian motion independent of $X$. Denoting by $\Phi$ the standard Gaussian distribution function, we set $Y':=G(X,\Phi(W_1))$, so that $\Law(X,Y')=\Law(X,Y)$.

    Let $(\mathcal{G}_s)_{s\in[0,1]}$ be the usual augmentation of the filtration generated by $X$ and $W$. By the martingale representation theorem, the martingale $N_s:=\E[Y'\mid\mathcal{G}_s]$ admits a continuous version
    \begin{equation*}
        N_s=U+\int_0^s\kappa_u dW_u,\qquad \E\left[\int_0^1\kappa_u^2du\right]=\E[Y'^2]-\E[U^2].
    \end{equation*}
    Since $Y'>0$, the strict positivity of $N$ throughout $[0,1]$ follows from the optional sampling theorem.

    Define
    \begin{equation*}
        S_t:=
        \begin{cases}
            (1-2t)X+2tU, & 0\le t\le 1/2,\\
            N_{2t-1}, & 1/2<t\le 1.
        \end{cases}
    \end{equation*}
    With respect to the filtration $\mathcal{F}_t:=\mathcal{G}_{(2t-1)^+}$, $S$ is a continuous, strictly positive, square-integrable submartingale with $S_0\sim\mu$ and $S_1\sim\nu$. Moreover, by construction, its dynamics admit the representation \eqref{eq:sdyn}, possibly on an enlarged probability space, with
    \begin{equation*}
        \sigma_t:=
        \begin{cases}
            0, & 0\le t\le 1/2,\\
            \sqrt{2}|\kappa_{2t-1}|, & 1/2<t\le 1,
        \end{cases}
        \qquad
        \Lambda_t:=
        \begin{cases}
            4S_t(U-X), & 0\le t<1/2,\\
            0, & 1/2\le t\le 1.
        \end{cases}
    \end{equation*}
    Finally, since
    \begin{equation*}
        \int_0^1\Lambda_tdt=U^2-X^2,\qquad \int_0^1\sigma_t^2dt=\int_0^1\kappa_u^2du,
    \end{equation*}
    we obtain
    \begin{equation*}
        \E\left[\int_0^1(\sigma_t^2+\Lambda_t)dt\right]=\E[Y'^2]-\E[X^2]<\infty.
    \end{equation*}
    Thus, $S\in\mathcal{S}(\mu,\nu)$ and, by Proposition~\ref{prop:correspondence}(ii), $\mathcal{M}_{equi}(\mu^R,\nu^R)$ is also non-empty.
\end{proof}

\begin{lemma}[Properties of the canonical center]\label{lemma:canonical}
   Let $\alpha\in\mathcal{P}(\R^d)$, and consider the functional $\Phi_\alpha$ defined in \eqref{eq:canonicalcenter}. Then $\Phi_\alpha$ is finite, continuous, strictly convex and coercive. Consequently, it admits a unique minimizer $c(\alpha):=\arg\min_{b\in\R^d}\Phi_\alpha(b)$. 

   Moreover, the canonical center satisfies $c((\tau_b)_\#\alpha)=c(\alpha)+b$ for $b\in\R^d$, and $c(Q_\#\alpha)=Qc(\alpha)$ for every $Q\in O(d)$.
   In particular, every probability measure $\alpha\in\mathcal{P}(\R^d)$ admits a unique translate whose canonical center is the origin.
\end{lemma}

\begin{proof}\label{proof:properties}
    Let $\psi(x):=\sqrt{1+\|x\|^2}$. Since $\psi$ is $1$-Lipschitz and strictly convex, $\Phi_\alpha$ is finite, $1$-Lipschitz and strictly convex. To establish coercivity, choose $R>0$ such that $p:=\alpha(B(0,R))>1/2$. By the triangle inequality and the Lipschitz property of $\psi$,
    \begin{equation*}
        \psi(x-b)-\psi(x)\ge
        \begin{cases}
            \|b\|-R-\sqrt{1+R^2}, & x\in B(0,R),\\
            -\|b\|, & x\notin B(0,R).
        \end{cases}
    \end{equation*}
    Consequently,
    \begin{equation*}
        \Phi_\alpha(b)\ge(2p-1)\|b\|-p\left(R+\sqrt{1+R^2}\right),
    \end{equation*}
    which, since $p>1/2$, implies coercivity. Hence $\Phi_\alpha$ admits a unique minimizer $c(\alpha)$.

    To establish the properties of $c$, observe that, for every $h\in\R^d$ and $Q\in O(d)$,
    \begin{align*}
        \Phi_{(\tau_h)_\#\alpha}(b)&=\Phi_\alpha(b-h)-\Phi_\alpha(-h),\\
        \Phi_{Q_\#\alpha}(b)&=\Phi_\alpha(Q^\top b).
    \end{align*}
    By uniqueness of the minimizer, we obtain $c((\tau_h)_\#\alpha)=c(\alpha)+h$ and $c(Q_\#\alpha)=Qc(\alpha)$. In particular, $(\tau_{-c(\alpha)})_\#\alpha$ is the unique translate of $\alpha$ whose canonical center is the origin.
\end{proof}

\begin{proof}[Proof of Lemma~\ref{lemma:mpositive}]\label{proof:mpositive}
    Without loss of generality, assume that $M$ is constructed with the centered Bass measure $\alpha$. By Proposition~\ref{prop:bassradial}, the Bass maps admit the radial representation \eqref{eq:radialbass}, with $h_t$ non-negative and non-decreasing. Writing $F(x)=\varphi(\|x\|)$ and choosing $h_1=\varphi'_+$, we first show that
    \begin{equation}\label{eq:a3}
        h_1(r)>0\qquad\text{for every }r>0.
    \end{equation}
    Suppose that $h_1(r_0)=0$ for some $r_0>0$. By monotonicity, $T_1=0$ Lebesgue-almost everywhere on $B(0,r_0)$. Since $\rho:=\alpha*\gamma_1^d$ has a strictly positive Lebesgue density and $(T_1)_\#\rho=\xi$, we obtain
    \begin{equation*}
        \xi(\{0\})=\rho(T_1^{-1}(\{0\}))\ge\rho(B(0,r_0))>0,
    \end{equation*}
    contradicting $\xi(\{0\})=0$.

    We next show that
    \begin{equation}\label{eq:a4}
        h_t(r)>0\qquad\text{for every }t<1,\ r>0.
    \end{equation}
    Fix $t<1$, $r>0$ and $e\in\mathbb{S}^{d-1}$. Let $Z\sim\gamma^d_{1-t}$ and define $Z_\|:=\langle Z,e\rangle$ and $Z_\perp:=(I_d-ee^\top)Z$. By the radial representation of $T_1$ and the identity $T_t(re)=\E[T_1(re+Z)]$, we obtain
    \begin{equation}\label{eq:a5}
        h_t(r)=\E\left[h_1\left(\sqrt{(r+Z_\|)^2+\|Z_\perp\|^2}\right)\frac{r+Z_\|}{\sqrt{(r+Z_\|)^2+\|Z_\perp\|^2}}\right].
    \end{equation}
    For $a>0$, define
    \begin{equation*}
        g_a(u):=h_1\left(\sqrt{u^2+a^2}\right)\frac{u}{\sqrt{u^2+a^2}},\qquad u\in\R.
    \end{equation*}
    By \eqref{eq:a3} and monotonicity of $h_1$, $g_a$ is odd and strictly increasing. Since $Z_\|$ and $Z_\perp$ are independent, $Z_\|$ is symmetric and $\|Z_\perp\|>0$ a.s., conditioning on $Z_\perp$ in \eqref{eq:a5} yields
    \begin{equation*}
        h_t(r)=\E[g_{\|Z_\perp\|}(r+Z_\|)]>\E[g_{\|Z_\perp\|}(Z_\|)]=0,
    \end{equation*}
    proving \eqref{eq:a4}.

    By radiality and continuity of $T_0$, we have $T_0(0)=0$. Since $M_0=T_0(B_0)\sim\eta$ and $\eta(\{0\})=0$, it follows that $\mathbb{P}(B_0=0)=0$. As $d\ge 2$, the Brownian motion $B$ almost surely never hits the origin. Together with \eqref{eq:a4}, this gives
    \begin{equation*}
        M_t=h_t(\|B_t\|)\frac{B_t}{\|B_t\|}\ne 0\qquad\text{for every }t\in[0,1),\quad\text{a.s.}
    \end{equation*}
    Since $M_1\sim\xi$ and $\xi(\{0\})=0$, we conclude that $\mathbb{P}(M_t\ne 0\,\forall t\in[0,1])=1$.
\end{proof}

\printbibliography

\end{document}